\documentclass[12pt,reqno]{amsart}

\usepackage{amsmath,amsthm,amsfonts,amssymb,mathrsfs}
\usepackage{txfonts}
\usepackage{xcolor}
\usepackage{tikz}
\usepackage[hidelinks,hypertexnames=false,pdfauthor={Jihua Sun},pdftitle={Extremal Steklov-Neumann boundary partitions of the disk}]{hyperref}
\allowdisplaybreaks

\newtheorem{theorem}{Theorem}[section]
\newtheorem{proposition}[theorem]{Proposition}
\newtheorem{lemma}[theorem]{Lemma}
\newtheorem{corollary}[theorem]{Corollary}
\theoremstyle{definition}

\theoremstyle{remark}

\numberwithin{equation}{section}

\newcommand{\D}{\mathbb D}
\newcommand{\R}{\mathbb R}

\newcommand{\Z}{\mathbb Z}
\newcommand{\A}{\mathcal A}
\newcommand{\E}{\mathcal E}
\newcommand{\Nop}{\mathcal N}
\newcommand{\Hcal}{\mathcal H}
\newcommand{\ind}{\mathbf 1}
\newcommand{\ip}[2]{\langle #1,#2\rangle_{L^2(\Gamma)}}

\title[Extremal Steklov--Neumann boundary partitions]
{Extremal Steklov--Neumann boundary partitions of the disk}
\author[J. Sun]{Jihua Sun}
\address{School of Mathematics and Statistics, Guangdong University of
Technology, Guangzhou 510520, Guangdong, P.~R.~China}
\email{2112414014@mail2.gdut.edu.cn}
\date{\today}
\begin{document}
\baselineskip=15pt

\begin{abstract}
We prove the first-eigenvalue case of the disk minimization conjecture of
Kao, Osting, Tan, and Viator [\emph{SIAM J. Control Optim.} 64 (2026),
2139--2162] and disprove it at every even index near the full Steklov
boundary. The first minimizer consists of two equal antipodal arcs.
We obtain sharp asymptotics for all minima and the even-index maxima,
and prove positivity and H\"older continuity of maximizing densities.
\end{abstract}
\maketitle
\enlargethispage{3pt}

\section{Introduction}\label{sec:introduction}

\subsection{The boundary partition problem}
Let $\D$ be the unit disk, and identify $\Gamma=\partial\D$ with
$\R/(2\pi\Z)$ by $z=e^{i\theta}$, with arc length $ds=d\theta$.
On a measurable set $E\subset\Gamma$ we impose a Steklov condition and
on its complement a homogeneous Neumann condition. The resulting problem is
\[
 \Delta U=0\quad\text{in }\D,\qquad
 \partial_\nu U=\sigma u\quad\text{on }E,\qquad
 \partial_\nu U=0\quad\text{on }\Gamma\setminus E,
\]
where $u=U|_\Gamma$ and $\nu$ is the outward unit normal. We count the
eigenvalues $0=\sigma_0(E)<\sigma_1(E)\le\sigma_2(E)\le\cdots$ with
multiplicity. Fix $0<\alpha<1$. Among all sets $E$ of length
$2\pi\alpha$, which minimize or maximize $\sigma_k(E)$?
The class includes all measurable boundary partitions, identified up to null sets.

A density allows us to treat limits of partitions. Set
$\A_\alpha=\{\rho\in L^\infty(\Gamma):0\le\rho\le1,\int_\Gamma\rho\,ds=2\pi\alpha\}$ and write $\lambda_k(\rho)$ for
the positive eigenvalues, in increasing order with multiplicity, of
\begin{equation}\label{eq:weighted-problem}
 \Delta U=0\quad\text{in }\D,\qquad \partial_\nu U=\lambda\rho u
 \quad\text{on }\Gamma .
\end{equation}
We use the real Sobolev spaces $H^1(\D)$ and $H^{1/2}(\Gamma)$, the
latter being the trace space of the former. The weak boundary equation
is $\int_\D\nabla U\cdot\nabla V\,dx=\lambda\int_\Gamma\rho uv\,ds$
for all $V\in H^1(\D)$, where $v=V|_\Gamma$.
In particular $\lambda_k(\ind_E)=\sigma_k(E)$. With
$\varepsilon=1-\alpha$ denoting the missing boundary fraction, put
\begin{equation}\label{eq:extrema}
 M_k(\varepsilon)=\min_{\rho\in\A_{1-\varepsilon}}\lambda_k(\rho),
 \qquad
 S_k(\varepsilon)=\max_{\rho\in\A_{1-\varepsilon}}\lambda_k(\rho).
\end{equation}

\subsection{The disk conjecture}
The weighted Steklov problem is natural in planar spectral geometry,
since conformal changes of domain act on the boundary density
\cite{CGGS,GP}. Ammari, Imeri, and Nigam \cite{AIN} studied the
perturbation caused by changing a short Steklov arc to a Neumann arc.
Kao, Osting, Tan, and Viator \cite{KOTV} formulated the fixed-length
extremal problems, proved the existence of relaxed extrema, and showed
that their values can be approached by boundary partitions.
Kao and Mohammadi \cite{KM} also studied eigenvalue optimization under
pointwise density bounds with a strictly positive lower bound.

Let $\mathcal I_\alpha^n$ be the union of the $n$ arcs of length
$2\pi\alpha/n$ centered at $2\pi j/n$, $0\le j<n$.
Numerical experiments led Kao, Osting, Tan, and Viator to conjecture
that $\ind_{\mathcal I_\alpha^{k+1}}$ is the unique minimizer up to
rotation \cite[Conjecture~1.6(1)]{KOTV}. On the maximizing side, the
constant density $\rho=\alpha$ maximizes $\lambda_1$
\cite[Theorem~1.7(1)]{KOTV}. For $k\ge2$ the authors predict a unique
profile up to rotation, with $k$ identical periods, each containing an
arc of density one and an arc of strictly positive convex density below
one \cite[Conjecture~1.6(2)]{KOTV}. They also predict simplicity at odd-index
minima and even-index maxima, and multiplicity two in the other cases.
Their comparison near the full Steklov boundary concerns the linearized
problems \cite[Theorem~1.7(3) and the subsequent discussion]{KOTV}.

\subsection{The first minimum and the even-index counterexamples}
\begin{theorem}\label{thm:main}
For every $0<\alpha<1$ and $\rho\in\A_\alpha$,
$\lambda_1(\rho)\ge\sigma_1(\mathcal I_\alpha^2)$. Equality holds
precisely for the indicators of rotations of $\mathcal I_\alpha^2$,
up to null sets. The optimal eigenvalue is simple.
\end{theorem}

For an even index the first-order perturbation of the full-circle
eigenvalue can agree for partitions with different numbers of arcs.
Their logarithmic correction distinguishes the two configurations below.

\begin{theorem}\label{thm:comparison}
Fix $m\ge1$. Let $F_{m,\varepsilon}$ be the complement of two
Neumann arcs of length $\pi\varepsilon$ centered at $0$ and
$\pi/(2m)$. As $\varepsilon\downarrow0$,
\[
 \sigma_{2m}(\mathcal I_{1-\varepsilon}^{2m+1})-
 \sigma_{2m}(F_{m,\varepsilon})
 =m^2\frac{2m-1}{2m+1}\,\varepsilon^2\log(1/\varepsilon)
   +O_m(\varepsilon^2).
\]
Consequently $\mathcal I_{1-\varepsilon}^{2m+1}$ fails to minimize
$\sigma_{2m}$ for all sufficiently small $\varepsilon>0$.
\end{theorem}

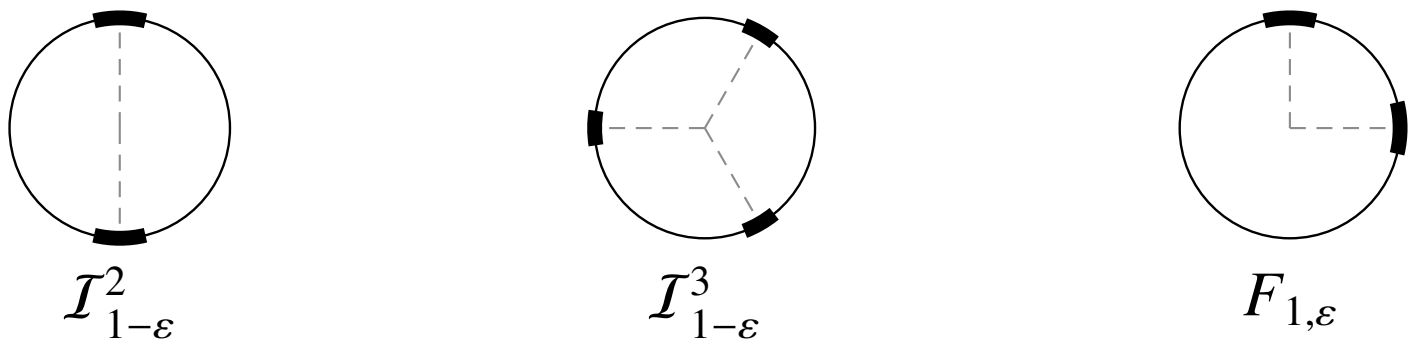
\begin{figure}[ht]
\centering
\begin{tikzpicture}[x=0.9cm,y=0.9cm]
  \foreach \cx/\centers/\hw/\lab in
    {0/{90,270}/13.5/{\mathcal I_{1-\varepsilon}^2},
     4.3/{60,180,300}/9/{\mathcal I_{1-\varepsilon}^3},
     8.6/{0,90}/13.5/{F_{1,\varepsilon}}}{
    \begin{scope}[shift={(\cx,0)}]
      \draw[line width=.45pt] (0,0) circle (.81);
      \foreach \ang in \centers {
        \draw[black!45,densely dashed,line width=.4pt] (0,0)--(\ang:.81);
        \draw[line width=2.8pt] ({\ang-\hw}:.81)
          arc[start angle={\ang-\hw},end angle={\ang+\hw},radius=.81];
      }
      \node at (0,-1.28) {$\lab$};
    \end{scope}
  }
\end{tikzpicture}
\caption{Thick segments denote the Neumann arcs. The total Neumann
length is the same in all three diagrams.}\label{fig:partitions}
\end{figure}

For $k=2$ the competing Neumann arcs are centered a quarter-circle
apart (Figure~\ref{fig:partitions}). The conjectured three-arc partition
and the two-arc competitor give the same first-order matrix on
$\operatorname{span}\{\cos\theta,\sin\theta\}$. The positive difference
in Theorem~\ref{thm:comparison} comes from the logarithmic singularity
of the Neumann-to-Dirichlet kernel on each short arc.

\subsection{Methods and further results}
Section~\ref{sec:preliminaries} puts the weighted problems on one
energy space and proves that every locally minimizing density takes
only the values zero and one. In Section~\ref{sec:proof}, strict
rearrangement for the logarithmic kernel first reduces a minimizing
partition for $\sigma_1$ to two arcs with antipodal centers. A reflection
argument then shows that they have the same length.

Section~\ref{sec:all-max} treats maximizers for arbitrary boundary
fractions. A local maximizer is positive and belongs to $C^{0,1/2}(\Gamma)$.
No partition is even locally maximizing in the symmetric-difference
metric. For $k\ge2$ every global maximizer equals one on an open arc
and is strictly below one on another. The proof of the first assertion
about arcs uses rigidity of free boundary harmonic disks.

In Section~\ref{sec:full-asymptotic} we resolve the two-dimensional
eigenspaces of the full disk under perturbations of the density. At an
even-index minimum the normalized missing mass tends subsequentially
to two equal atoms with opposite $2m$th Fourier phases. At an odd-index
minimum it approaches the predicted system of equally spaced gaps in
relative $L^1$ distance. We also determine the first two nonzero
corrections at the first minimum and the multiplicities at both extrema
for every fixed index near $\alpha=1$. At $\alpha=1$ itself only
$\rho=1$ is admissible, and each positive integer is a double eigenvalue.

\section{Variational formulation and minimizing densities}\label{sec:preliminaries}

For a real trace $u\in H^{1/2}(\Gamma)$ let $U$ denote its harmonic
extension. Write $\E(u,v)=\int_\D\nabla U\cdot\nabla V\,dx$ and
$\E(u)=\E(u,u)$. With $\widehat u(n)=(2\pi)^{-1}\int_\Gamma
u(\theta)e^{-in\theta}\,d\theta$, one has
\begin{equation}\label{eq:fourier-energy}
 \E(u)=2\pi\sum_{n\ne0}|n|\,|\widehat u(n)|^2.
\end{equation}
The Dirichlet-to-Neumann operator $\Lambda=|D_\theta|$ has multiplier
$|n|$. Its inverse on functions of mean zero, extended by zero on
constants, will be denoted by $\Nop$. Its multiplier $1/|n|$ for
$n\ne0$ gives
\begin{equation}\label{eq:kernel}
 (\Nop f)(\theta)=\frac1{2\pi}\int_\Gamma K(\theta-t)f(t)\,dt,
 \qquad K(t)=-2\log(2|\sin(t/2)|).
\end{equation}
In particular $\Nop:L^2(\Gamma)\to H^1(\Gamma)$ and $\int_\Gamma K=0$.

Harmonic extension minimizes energy for a given trace. The first
positive eigenvalue therefore satisfies
\begin{equation}\label{eq:rayleigh}
 \lambda_1(\rho)=
 \min_{\int_\Gamma\rho u=0,\ \int_\Gamma\rho u^2>0}
 \frac{\E(u)}{\int_\Gamma\rho u^2\,ds},\qquad u\in H^{1/2}(\Gamma).
\end{equation}
To treat all indices on a common space, let
$H=\{u\in H^{1/2}(\Gamma):\widehat u(0)=0\}$ with inner product
$\E(\cdot,\cdot)$. Define $A_\rho$ on $H$ by
\begin{equation}\label{eq:mass-form}
 \E(A_\rho u,v)=\int_\Gamma\rho uv\,ds-
 \frac{1}{2\pi\alpha}\int_\Gamma\rho u\,ds\int_\Gamma\rho v\,ds,
 \qquad T=A_1 .
\end{equation}
Subtracting the $\rho$-weighted mean from a trace leaves its energy
unchanged. Thus the positive eigenvalues of $A_\rho$, in decreasing
order, are $1/\lambda_k(\rho)$. This operator is compact by the compact
embedding $H^{1/2}(\Gamma)\hookrightarrow L^2(\Gamma)$. Its quadratic
form is positive definite on each finite-dimensional space of mean-zero
trigonometric polynomials, since a nonconstant polynomial cannot be
constant on a set of positive measure. Hence every positive index occurs.
Also $0\le A_\rho\le T$ and $\|T\|=1$, so $\lambda_k(\rho)\ge1$.

\begin{lemma}\label{lem:existence}
Each $\lambda_k$ is weakly* continuous on $\A_\alpha$. Both extrema
are attained there, and their values agree with the infimum and
supremum over partitions of the prescribed length.
\end{lemma}

\begin{proof}
We recall the argument of \cite[Theorems~1.1 and~1.3]{KOTV}.
The image of the unit ball of $H$ in $L^2(\Gamma)$ is relatively
compact, as is the set of products of any two such traces in $L^1$.
Weak* convergence of uniformly bounded densities is uniform on compact
sets of $L^1$ test functions. Hence \eqref{eq:mass-form} gives operator
norm convergence and the min--max principle gives the asserted
continuity. Weak* compactness yields existence. To approximate a
given $\rho$, divide $\Gamma$ into equal arcs and take in each arc
$J$ an initial subarc of length $\int_J\rho\,ds$. The indicators
of their unions have the prescribed mass and converge weakly* to
$\rho$, first by testing against continuous functions and then by
density in $L^1(\Gamma)$.
\end{proof}

\begin{lemma}\label{lem:boundary-zeros}
Every nonzero real eigenfunction of \eqref{eq:weighted-problem}
at a positive eigenvalue has a trace $u\in H^1(\Gamma)$ whose zero
set has measure zero.
\end{lemma}

\begin{proof}
The Fourier equation $\Lambda u=\lambda\rho u\in L^2$ gives
$u\in H^1(\Gamma)$. The holomorphic function $F=U_x-iU_y$ belongs
to the Hardy space $\Hcal^2(\D)$, since
$\sum n^2|\widehat u(n)|^2<\infty$. Its boundary values satisfy
$e^{i\theta}F=\partial_\nu U-iu'$ almost everywhere. On the zero set
of $u$ the normal derivative vanishes by the boundary equation, and
the absolutely continuous representative of $u$ has derivative zero
almost everywhere on that set. If the set had positive measure, Hardy
space boundary uniqueness \cite[Chapter~2]{Duren} would give $F=0$.
Then $U$ would be constant and its weighted mean zero would give $U=0$.
\end{proof}

\begin{theorem}\label{thm:attainment}
For every $k\ge1$, each $L^\infty$-local minimizer of $\lambda_k$ on
$\A_\alpha$ is an indicator. In particular, the minimum over boundary
partitions is attained.
\end{theorem}

\begin{proof}
We use the finite-dimensional mass constraints of \cite[Theorem~4.1]{KM},
where a two-valued global minimizer was obtained for densities bounded
away from zero. Let $\rho$ be a local minimizer and put $\lambda=\lambda_k(\rho)$.
Let $V$ be spanned by real eigenfunctions $v_0,\ldots,v_k$, orthonormal
in $L^2(\rho\,ds)$, including the constant $v_0$. If $\{0<\rho<1\}$
has positive measure, then so does
$S=\{\delta\le\rho\le1-\delta\}$ for some $\delta>0$.
There is a bounded nonzero $q$ supported on $S$ with
$\int_\Gamma qv_iv_j\,ds=0$ for all $i,j$: take a linear combination of
indicators of more disjoint positive-measure subsets of $S$ than
there are constraints. In particular $\int_\Gamma q\,ds=0$.

For sufficiently small $t\ne0$, $\rho_t=\rho+tq$ is admissible and the
mass form $\int\rho_t uv$ agrees with $\int\rho uv$ on $V$. Taking $V$
in the min--max principle gives $\lambda_k(\rho_t)\le\lambda$, and
local minimality gives equality. The eigenspaces of $\rho_t$ below
$\lambda$, including constants, have total dimension at most $k$.
Choose a nonzero $v\in V$ orthogonal to them in $L^2(\rho_t\,ds)$.
Its quotient is at least $\lambda$ by this orthogonality and at most
$\lambda$ since it is unchanged on $V$. Equality gives a
$\lambda$-eigenfunction for both densities, by the equality case of
the variational principle for $\rho_t$ and by expansion in the old
basis for $\rho$. Subtracting the weak equations gives $qv=0$ almost
everywhere, contrary to Lemma~\ref{lem:boundary-zeros}. The global
assertion now follows from Lemma~\ref{lem:existence}.
\end{proof}

\section{The first positive eigenvalue}\label{sec:proof}

\subsection{Duality and rearrangement}
By Theorem~\ref{thm:attainment} it suffices to classify the minimizing
sets. Write $\ip{\cdot}{\cdot}$ for the real $L^2(\Gamma)$ inner product.

\begin{lemma}\label{lem:dual}
For $E\subset\Gamma$ measurable of positive length, let
$\Hcal_E=\{f\in L^2(\Gamma):f=0\ \text{a.e. on }\Gamma\setminus E,\int_\Gamma f=0\}$. Then
\begin{equation}\label{eq:dual}
 \sigma_1(E)^{-1}=\max_{0\ne f\in\Hcal_E}
             \frac{\ip{\Nop f}{f}}{\|f\|_2^2}.
\end{equation}
For a first eigenfunction with trace $u$, the maximum is attained by
$f=\ind_Eu$, and $u=\sigma_1(E)\Nop f+c$ for some constant $c$.
\end{lemma}

\begin{proof}
For $0\ne f\in\Hcal_E$ let $v=\Nop f-|E|^{-1}\int_E\Nop f\,ds$.
Then $Q=\ip{\Nop f}{f}=\E(v)=\int_Efv\,ds>0$.
Cauchy--Schwarz and \eqref{eq:rayleigh} give
$\sigma_1(E)\le Q/\int_E v^2\,ds\le\|f\|_2^2/Q$.
For $f=\ind_Eu$, the equation $\Lambda u=\sigma_1(E)f$ and
$\int_Eu\,ds=0$ give $v=u/\sigma_1(E)$ and equality throughout.
\end{proof}

For bounded real $f$ set $f^\#=(f+M)^*-M$, where $M>\|f\|_\infty$
and $^*$ denotes symmetric decreasing rearrangement about $0$ on
the circle. The result is independent of $M$ and equimeasurable with $f$.
For mean-zero $f$,
\begin{equation}\label{eq:rearrangement}
 \ip{\Nop f}{f}\le\ip{\Nop f^\#}{f^\#},
\end{equation}
with equality for nonzero $f$ precisely when $f$ is a rotation of
$f^\#$ almost everywhere. Indeed $K+2\log 2$ is nonnegative,
integrable and strictly decreasing in circular distance. Apply the
circular Riesz rearrangement inequality with both functions equal to
$f+M$ and use its equality case \cite[Theorem~2]{BH};
see also \cite{Baernstein,CCM}. The added constants contribute terms
unchanged by rearrangement.

\begin{proposition}\label{prop:two-arcs}
Let $E$ minimize $\sigma_1$ at length $2\pi\alpha$, and let $u$ be
the trace of any nonzero first eigenfunction $U$. After a rotation,
for some $A,B>0$ with $A+B=\pi\alpha$,
\begin{equation}\label{eq:two-arcs}
 E=E_{A,B}:=\{|\theta|<A\}\cup\{|\theta-\pi|<B\}
 \quad\text{up to null sets}.
\end{equation}
The trace is positive almost everywhere on the first arc and negative
almost everywhere on the second. It is even and nonincreasing on
$[0,\pi]$, and $-\partial_\theta U\ge0$ in the upper half disk.
\end{proposition}

\begin{proof}
By Lemma~\ref{lem:boundary-zeros}, $f=\ind_Eu$ is bounded, has
mean zero and has nonzero set of measure $|E|$.
Thus $E^\#=\{f^\#\ne0\}$ is admissible and
\[
 \frac1{\sigma_1(E)}
 \le \frac{\ip{\Nop f^\#}{f^\#}}{\|f^\#\|_2^2}
 \le \frac1{\sigma_1(E^\#)}\le\frac1{\sigma_1(E)} .
\]
Equality in \eqref{eq:rearrangement} allows us to rotate so that
$f=f^\#$. Its positive and negative sets are nonempty arcs centered
at $0$ and $\pi$, respectively, and cover $E$ up to a null set.

To obtain monotonicity in the disk, use $u=\sigma_1(E)\Nop f+c$.
At radius $r<1$ the kernel in \eqref{eq:kernel} is
$K_r(t)=-\log(1-2r\cos t+r^2)$. Its convolution with
$\ind_{(-s,s)}$ has derivative
$K_r(\theta+s)-K_r(\theta-s)\le0$ for $0<\theta<\pi$ and $0\le s\le\pi$,
since $\cos(\theta-s)-\cos(\theta+s)=2\sin\theta\sin s\ge0$.
Writing $f+M$ as an integral of indicators of its superlevel arcs
gives $\partial_\theta U\le0$. Evenness follows from the kernel,
and continuity up to the circle gives monotonicity of the trace.
\end{proof}

\subsection{Endpoint variation and reflection}
\begin{lemma}\label{lem:endpoint}
In the coordinates of Proposition~\ref{prop:two-arcs},
$u(A)=-u(\pi-B)>0$.
\end{lemma}

\begin{proof}
Put $E_t=E_{A+t,B-t}$ and
$J(t)=\int_{E_t}u^2\,ds-|E|^{-1}(\int_{E_t}u\,ds)^2$.
Subtracting the mean on $E_t$ in
\eqref{eq:rayleigh} gives
$\sigma_1(E)\le\sigma_1(E_t)\le\E(u)/J(t)$ for small $t$, with
equality at $t=0$. Thus $J'(0)=2u(A)^2-2u(\pi-B)^2=0$.
Continuity and the signs on the arcs give the opposite signs of the
endpoint values. If both vanished, monotonicity would force $u=0$
on $[A,\pi-B]$, which has positive length. Lemma~\ref{lem:boundary-zeros}
excludes this.
\end{proof}

We use the following local consequence of the Fourier formula. Let $W\in H^1(\D)$
be harmonic with Neumann datum $g\in L^2(\Gamma)$, and suppose
$g\in H^1$ on a neighborhood of $[a,b]$, where $0<b-a<2\pi$.
On the sector $S=\{0<r<1,\ a<\theta<b\}$, $w=\partial_\theta W$
belongs to $H^1(S)$ and
\begin{equation}\label{eq:local-green}
 \int_S\nabla w\cdot\nabla\varphi\,dx
 =\int_a^b g'(\theta)\varphi(e^{i\theta})\,d\theta
\end{equation}
for $\varphi\in H^1(S)$ of zero trace on the radial sides.
Indeed, split $g=g_1+g_2$ with a smooth cutoff so that
$g_1\in H^1(\Gamma)$ and $g_2$ vanishes near $[a,b]$. Up to a
constant, $W$ is the sum of the harmonic extensions of $\Nop g_i$.
For $g_1$ the angular derivative has Fourier coefficients
$i\operatorname{sgn}(n)\widehat g_1(n)$, hence finite Dirichlet
energy and normal derivative $g_1'$. Test this global equation
with the zero extension of $\varphi$. For $g_2$ the logarithmic
potential is smooth near the closed sector and its normal derivative
on the circular side is the constant $-\widehat g_2(0)$.
Integration by parts for its angular derivative gives zero contribution
there, which proves \eqref{eq:local-green}.

\begin{lemma}\label{lem:equal-lengths}
The half-lengths in \eqref{eq:two-arcs} satisfy $A=B$.
\end{lemma}

\begin{proof}
If they differ, replace $U(z)$ by $-U(-z)$ if necessary so that $A>B$.
Set $j=\pi-B$, $c=(A+j)/2$ and $S=\{0<r<1,\ c<\theta<\pi\}$.
Thus $A<c<j<\pi$, $2c-\pi=A-B>0$. Reflect in the ray of angle $c$,
writing $R(r,\theta)=(r,2c-\theta)$, and put
$W=U+U\circ R$, $w=\partial_\theta W$, $h=-\partial_\theta U$.
Write $F(\theta)=u(\theta)+u(2c-\theta)$ and $\rho=\ind_E$.
On a neighborhood of $[c,\pi]$ the two reflected densities agree.
Both vanish on $(c,j)$ and both equal one on $(j,\pi)$, so the
normal derivative of $W$ there is $g=\sigma_1(E)\rho F$.
By Lemma~\ref{lem:endpoint}, $F(j)=0$, which removes the only possible
jump. Thus $g\in H^1$ locally and $g'=\sigma_1(E)\rho F'$ there.
The trace of $w$ on the circular side is $F'$ by harmonic extension.
It follows from \eqref{eq:local-green} that
\[
 \int_S\nabla w\cdot\nabla\varphi\,dx
 =\sigma_1(E)\int_c^\pi\rho w\varphi\,d\theta
\]
for tests vanishing on both radial sides.

On those sides $w(r,c)=0$ and
$w(r,\pi)=h(r,A-B)-h(r,\pi)=h(r,A-B)\ge0$, by evenness and
Proposition~\ref{prop:two-arcs}. Hence $w_-=\max\{-w,0\}$ is an
admissible test, and
$\int_S|\nabla w_-|^2=\sigma_1(E)\int_c^\pi\rho w_-^2$.
If $w_-\ne0$, the common value is positive. Extend $w_-$ by zero
in the rest of the upper half disk, then oddly across the real
diameter. The resulting function lies in $H^1(\D)$, has weighted
mean zero by evenness of $\rho$, and has Rayleigh quotient
$\sigma_1(E)$. It must be harmonic, since harmonic replacement
preserves its trace and equality of energies forces equality with its
replacement. Yet it vanishes on an open sector. This contradiction
shows that $w\ge0$ on $S$.

Thus $F'\ge0$ almost everywhere on $(c,\pi)$ and $F(j)=0$. It follows
that $u(A-B+s)+u(\pi-s)=F(\pi-s)\ge0$ for $0\le s\le B$.
Integration, evenness and the zero mean on $E$ give
\[
 0\le\int_{A-B}^Au\,d\theta+\int_{\pi-B}^\pi u\,d\theta
   =-\int_0^{A-B}u\,d\theta<0,
\]
where the strict inequality follows from $u(\theta)\ge u(A)>0$
on $[0,A-B]$. Hence $A=B$.
\end{proof}

For the first positive eigenvalue, the disk conjecture
\cite[Conjecture~1.6(1)]{KOTV} asserts that the indicator of two
equal antipodal arcs is the unique minimizing density up to rotation,
and that the eigenvalue there is simple.

\begin{proof}[Proof of Theorem~\ref{thm:main}]
A minimizing density exists and is an indicator by
Lemma~\ref{lem:existence} and Theorem~\ref{thm:attainment}.
Proposition~\ref{prop:two-arcs} and Lemma~\ref{lem:equal-lengths}
identify its set as a rotation of $\mathcal I_\alpha^2$.
Every such rotation attains the same value. Fix one component $I$
of $\mathcal I_\alpha^2$. By Proposition~\ref{prop:two-arcs}, for
every nonzero real first eigenfunction the positive and negative
sets of $\ind_{\mathcal I_\alpha^2}u$ are the two whole components
up to null sets. Hence $u$ has one nonzero sign almost everywhere
on $I$. The real linear functional $U\mapsto\int_Iu\,ds$ thus has
trivial kernel on the first eigenspace, proving simplicity.
\end{proof}

\section{Maximizing densities}\label{sec:all-max}

For the maximum, the distinction between a density and a partition
is essential. We first obtain an estimate valid at every local maximum,
including multiple eigenvalues. Throughout this section $0<\alpha<1$.

\begin{lemma}\label{lem:max-boundary}
Let $\rho\in\A_\alpha$ be an $L^\infty$-local maximizer of
$\lambda=\lambda_k(\rho)$. There is a vector $w$ whose components
belong to the real $\lambda$-eigenspace of boundary traces and which,
with $M=\max_\Gamma|w|$, satisfies
\[
 \int_\Gamma\rho|w|^2\,ds=1,\qquad
 |w|=M\quad\text{a.e. on }\{\rho<1\},\qquad
 \rho\ge\frac{\alpha}{2\lambda}\quad\text{a.e. on }\Gamma .
\]
\end{lemma}

\begin{proof}
Choose a real basis $u_1,\ldots,u_d$ of boundary traces for the full
eigenspace, orthonormal in $L^2(\Gamma,\rho\,ds)$. For
$\eta\in\A_\alpha$ the matrix $B(\eta)$ with entries
$\int_\Gamma(\eta-\rho)u_i u_j\,ds$ cannot be negative definite:
the first derivatives of all branches from $\lambda$ along
$\rho+t(\eta-\rho)$ are the eigenvalues of $-\lambda B(\eta)$
\cite[Lemma~2.2(e)]{KOTV}. Indeed the centered mass form in \eqref{eq:mass-form} varies
quadratically along the segment. In the energy-orthonormal basis
represented modulo constants by $u_i/\sqrt\lambda$, its derivative
on the eigenspace is $B(\eta)/\lambda$,
since all $u_i$ have zero $\rho$-mean. Taking reciprocals gives
the asserted derivatives. The convex set of matrices $B(\eta)$
contains zero. Separating it from the open cone of negative definite
matrices gives $P\ge0$ with $\operatorname{tr}P=1$ and
$\operatorname{tr}(PB(\eta))\ge0$ for every $\eta$. Thus
$w=P^{1/2}(u_1,\ldots,u_d)^{\mathsf T}$ has weighted squared norm one,
and $\rho$ minimizes $\int_\Gamma\eta|w|^2\,ds$ over $\A_\alpha$.
The bathtub principle \cite[Theorem~1.14]{LL} gives a number $c$ such that $|w|^2\le c$ on
$\{\rho>0\}$ and $|w|^2\ge c$ on $\{\rho<1\}$, almost everywhere.

The trace $w$ is continuous since $\Lambda w=\lambda\rho w\in L^2$
gives $w\in H^1(\Gamma)$. Let $W$ be its harmonic extension.
The zero weighted mean gives $|W(0)|\le(1-\alpha)M$. At a point
$z=e^{i\theta}$ where $|w|=M$, put $a=w(\theta)/M$. Applying the
Poisson formula to the nonnegative function $M-a\cdot w$ gives
\[
 \frac{M-a\cdot W(rz)}{1-r}\ge
 \frac{M-a\cdot W(0)}{1+r}\ge\frac{\alpha M}{1+r}.
\]
The Poisson extension of $g=\lambda\rho w$ equals $r\partial_r W$.
Integrating the radial derivative shows that the left side tends
to $a\cdot g(\theta)$ at Lebesgue points of $g$. It tends to zero
at every interior point of an arc where $g=0$ almost everywhere.
If $M^2>c$, the threshold condition forces $g=0$ on an open
neighborhood of a maximum point, contradicting the displayed bound.
Since $\{\rho<1\}$ has positive measure, $M^2=c$ and $|w|=M$
almost everywhere there. At almost every such point the radial bound
gives $\lambda\rho M\ge\alpha M/2$. On $\{\rho=1\}$ the assertion
follows from $\lambda\ge1$ by \eqref{eq:mass-form}.
\end{proof}

\begin{theorem}\label{thm:max-regular}
Every $L^\infty$-local maximizing density for $\lambda_k$ has a
representative in $C^{0,1/2}(\Gamma)$. It satisfies
$\rho(\theta)\ge\alpha/(2\lambda_k(\rho))$ at every point.
\end{theorem}

\begin{proof}
Use $w,M,\lambda$ from Lemma~\ref{lem:max-boundary}. Write $\mathsf H$ for the
circular Hilbert transform with multiplier $-i\operatorname{sgn}n$.
We use its boundedness on $L^s$, $1<s<\infty$, and on $C^{0,\beta}$,
$0<\beta<1$ \cite{Zygmund}.
Since $\Lambda w=\lambda\rho w\in L^\infty$, $w'=-\mathsf H\Lambda w\in L^s$
for $1<s<\infty$, and in particular $w\in C^{0,7/8}$.
Put $v=M^2-|w|^2$, $p=\Lambda v$, $q=-v'$, and set
\[
 G(x)=\frac1{4\pi}\int_{-\pi}^{\pi}
 \frac{|w(x)-w(x-t)|^2}{\sin^2(t/2)}\,dt,\qquad F=G-2\lambda|w|^2.
\]
Translating $x$ by $h$ changes the numerator by at most
$C|t|^{7/8}\min(|t|,|h|)^{7/8}$. Integration over $|t|\le|h|$
and its complement gives $G\in C^{0,3/4}$. The singular integral
formula for $\Lambda$ gives $\Lambda|w|^2=2w\cdot\Lambda w-G$,
first for smooth $w$ and then by mollification, since the integrand
in $G$ is $O(|t|^{-1/4})$. Thus
$\mu:=p-F=2\lambda M^2(1-\rho)\ge0$ and $v\mu=0$ almost everywhere.
The derivative of the absolutely continuous function $v$ vanishes
almost everywhere on its zero set, so $q\mu=0$ and $pq=Fq$.

Now $q=\mathsf H p$, $\mathsf H q=-p$, and $p+iq$ has only strictly positive Fourier
modes. Its square has the same property, by Poisson approximation in
$L^4$. Hence $p^2-q^2=-2\mathsf H(pq)$, which yields
\begin{equation}\label{eq:hilbert-contact}
 \mu^2-q^2=F^2-2\bigl(\mathsf H(Fq)-F\mathsf H q\bigr).
\end{equation}
Since $\mu\ge0$ and $q\mu=0$, $\mu$ is the square root of the positive
part of the right side. We estimate its regularity. With
$K(t)=(2\pi)^{-1}\cot(t/2)$, the commutator kernel is
$K(x-t)(F(t)-F(x))$. For $h=|x-y|$ in circular distance, the integrals
at both points over $|x-t|\le3h$ are $O(h^{5/8})$ by H\"older's
inequality and $q\in L^8$. On the complement the two kernels differ
by at most $C(h^{3/4}|x-t|^{-1}+h|x-t|^{-5/4})$, which gives the same
bound after integration against $q$. Equation~\eqref{eq:hilbert-contact}
therefore gives $\rho\in C^{0,1/4}$. Boundedness of $\mathsf H$ on this
H\"older space gives $w\in C^{1,1/4}$.

Under this improved bound one may differentiate $G$: its differentiated
integrand is $O(|t|^{-3/4})$. At points distance $h$ apart the increments
$w(x)-w(x-t)$ and $w'(x)-w'(x-t)$ change by $O(|t|h^{1/4})$ and
$O(\min(|t|,h)^{1/4})$, respectively. Splitting the integral at
$|t|=h$ gives $|G'(x)-G'(y)|\le Ch^{1/4}(1+|\log h|)$, so
$F\in C^{1,1/8}$. Taylor's formula now shows that the commutator
kernel extends continuously across the diagonal, with $x$ derivative
$O(|x-t|^{-7/8})$ away from it: the two terms of order $(x-t)^{-1}$
cancel. As $q$ is bounded, integrating this derivative shows that the
commutator is Lipschitz. Taking the square root in
\eqref{eq:hilbert-contact} gives $\rho\in C^{0,1/2}$. Continuity
extends the lower bound of Lemma~\ref{lem:max-boundary} to all of $\Gamma$.
\end{proof}

\begin{corollary}\label{cor:partition-max}
No partition is a local maximizer of $\sigma_k$ in the distance
$d(E,F)=|E\mathbin\triangle F|$. In every maximizing sequence of
finite unions of arcs, the minimum number of arcs needed tends to infinity.
\end{corollary}

\begin{proof}
Given $\eta\in\A_\alpha$, choose equal-mass partitions $F_n$ with
$\mathbf1_{F_n}\rightharpoonup^*\eta$ as in Lemma~\ref{lem:existence}.
For every admissible $E$,
$|F_n\triangle E|=|F_n|+|E|-2\int_E\mathbf1_{F_n}\,ds
\to\|\eta-\mathbf1_E\|_1$.
By the same lemma, a
locally maximizing partition would therefore be a relaxed $L^1$-local
maximizer, hence also an $L^\infty$-local maximizer. Its zero set
contradicts Lemma~\ref{lem:max-boundary}.
For fixed $N$, unions of at most $N$ arcs of prescribed total length
are compact in the symmetric-difference metric, by passage to limits
of endpoints. A maximizing sequence with a bounded subsequence of arc
counts would thus yield a maximizing partition.
\end{proof}

\begin{corollary}\label{cor:free-convex}
If the eigenvalue at a local maximizer is simple, then on every open
arc $I$ with $\rho<1$ almost everywhere the density is real analytic
and $\rho''>0$ in the angular variable.
\end{corollary}

\begin{proof}
The trace $w$ in Lemma~\ref{lem:max-boundary} is now scalar. It equals
$sM$ throughout $I$, with $s\in\{-1,1\}$. Taking the radial limit
in the Poisson formula for $M-sW$ gives
\[
 \lambda M\rho(\theta)=\frac1{4\pi}\int_{\Gamma\setminus I}
 (M-sw(t))\csc^2\!\left(\frac{\theta-t}{2}\right)\,dt .
\]
The kernel extends holomorphically in $\theta$ near each compact
subarc of $I$, and its second angular derivative is positive. Since
$M-sw$ is nonnegative and positive on a set of positive measure,
differentiation proves the claim.
\end{proof}

\begin{lemma}\label{lem:constant-perturbation}
For $k\ge2$, arbitrarily small $L^\infty$ perturbations of the constant
density $\alpha$ strictly increase $\lambda_k$.
\end{lemma}

\begin{proof}
Put $n=\lceil k/2\rceil$, $\rho_t=\alpha(1+t\cos(k\theta))$ and
$\nu=\alpha\lambda$. For small $|t|$ the density is admissible, and
the equation is $\Lambda u=\nu(1+t\cos(k\theta))u$.
For $k=2n$ the compression of multiplication by $\cos(k\theta)$ to
the modes $\pm n$ has zero diagonal and off-diagonal entries $1/2$.
Thus the branches are $n\pm nt/2+O(t^2)$, giving the claim for the
upper one \cite[Theorem~1.7(2)]{KOTV}.

For $k=2n-1\ge3$, multiplication by $\cos(k\theta)$ preserves the
Fourier residue classes modulo $k$, and $n$ and $-n$ lie in distinct
classes. The eigenvalue $n$ is simple in its class. Its branch and
an eigenvector with $n$th coefficient one are analytic near zero,
by the implicit function theorem on the complementary modes, where
$\Lambda-n$ is invertible from $H^1$ to $L^2$. The linear coefficient
of $\nu$ vanishes. The first-order coefficients of the eigenvector
are zero except at $j=n\pm k$, where they equal $n/[2(|j|-n)]$.
Substituting into the equation in the $n$th mode gives
\begin{equation}\label{eq:odd-oscillation}
 \nu(t)=n+\frac{n^2(n-1)}{2(2n-1)}t^2+O(t^3).
\end{equation}
Complex conjugation supplies the same eigenvalue in the class of $-n$.
By the spectral gap at $n$, these two branches exhaust the cluster.
\end{proof}

\begin{theorem}\label{thm:saturated}
For each $k\ge2$, $\max_{\rho\in\A_\alpha}\lambda_k(\rho)>
\lceil k/2\rceil/\alpha$. Every global maximizing density equals one
on some nonempty open arc and lies strictly between zero and one
on another.
\end{theorem}

\begin{proof}
The value bound follows from Lemma~\ref{lem:constant-perturbation}.
Take $w,M,\lambda$ from Lemma~\ref{lem:max-boundary} at a global
maximizer. If $|w|<M$ at some point, continuity gives an open arc
on which $\rho=1$. It remains to exclude $|w|\equiv M$.
In that case $\Phi=W/M$ is a nonconstant finite-energy harmonic map
into the closed unit ball with boundary trace on the sphere.
Since $\partial_\nu\Phi=\lambda\rho\Phi$, its first variation
vanishes for every bounded $H^1$ variation tangent to the sphere
on the boundary. Free boundary regularity \cite{LP} gives smoothness
up to the boundary. The free boundary disk rigidity theorem
\cite{FS}, in the form of \cite[Proposition~4.1]{V}, then identifies $\Phi$, in oriented coordinates on an
equatorial plane, with a finite Blaschke product $B$ of degree $s\ge1$.
On $\Gamma$ we have $|B'|=\lambda\rho$, and integration gives
$s=\alpha\lambda$.

Let $B_j$ be the product of the first $j$ Blaschke factors and set
$q_j=|B_j'|$ on $\Gamma$. The difference $q_{j+1}-q_j$ is the positive
Poisson kernel of the added zero. The quadratic form
$Q_j(v)=\int_\Gamma v\Lambda v\,ds-\int_\Gamma q_jv^2\,ds$
on real $H^{1/2}$ traces (the first integral is read by duality)
has $\Re B_j,\Im B_j$ in its nullspace. They are independent since
$B_j$ maps the circle onto itself. Constants give
$\operatorname{ind}Q_1\ge1$. Each added factor makes the form strictly
negative on the sum of the preceding negative space and nullspace.
This gives $\operatorname{ind}Q_s\ge2s-1$, as in \cite[Lemma~4.2]{V}.
Since $\lambda_k(q_s)=1$, the number of eigenvalues below one,
counting the zero eigenvalue, is at most $k$. Hence
$s\le\lceil k/2\rceil$, contrary to the strict value bound.
The second open arc follows from continuity, the pointwise lower bound
and $\int_\Gamma\rho\,ds<2\pi$.
\end{proof}

\section{Extrema near the full Steklov boundary}\label{sec:full-asymptotic}

Take $\alpha=1-\varepsilon$, put $L_\varepsilon=\log(1/\varepsilon)$,
and denote the minimum and maximum of $\lambda_k$ on $\A_{1-\varepsilon}$
by $M_k(\varepsilon)$ and $S_k(\varepsilon)$. We first compare the two
partitions in Theorem~\ref{thm:comparison}. The same spectral reduction
then gives bounds uniform over the entire admissible class.

\subsection{Reduction to the double eigenvalues of the disk}
Write $g=1-\rho$ and $d\nu_\varepsilon=g\,ds/(2\pi\varepsilon)$.
On the mean-zero energy space $H$ set $C=T-A_\rho$ and define $B$ by
$\E(Bu,v)=\int_\Gamma guv\,ds$. Subtracting the $\rho$-mean gives

\[
\E(Cu,v)=\E(Bu,v)+\frac{\int_\Gamma gu\,ds\int_\Gamma gv\,ds}{2\pi(1-\varepsilon)}.
\]

By H\"older's inequality and $H^{1/2}(\Gamma)\hookrightarrow L^4(\Gamma)$,
$0\le B\le C$ and $\|C\|=O(\sqrt\varepsilon)$ uniformly in $g$.
Fix $m\ge1$. Write $e_{n,1}=\cos(n\theta)/\sqrt{\pi n}$ and
$e_{n,2}=\sin(n\theta)/\sqrt{\pi n}$ for the energy-orthonormal Fourier
basis. Let $P$ project onto the eigenspace of $T$ at $t=1/m$ and set
$Q=I-P$. Thus $PH$ is spanned by $e_{m,1},e_{m,2}$. Put
$z_\varepsilon=\int e^{2im\theta}\,d\nu_\varepsilon$.

\begin{lemma}\label{lem:cluster}
For small $\varepsilon$, the reciprocals $\mu_-=1/\lambda_{2m}(\rho)$
and $\mu_+=1/\lambda_{2m-1}(\rho)$ are the only two eigenvalues of
$T-C$ near $t$, counted with multiplicity. Define

\begin{equation}\label{eq:schur}
R_s=(sI-Q(T-C)Q)^{-1}\ \text{on }QH,\qquad
D(s)=tI-PCP+PCQ R_s QCP\ \text{on }PH.
\end{equation}

Then $\mu_-$ is the smaller eigenvalue of $D(\mu_-)$ and $\mu_+$ the larger
eigenvalue of $D(\mu_+)$. Uniformly for $|s-t|=O_m(\sqrt\varepsilon)$,
\begin{equation}\label{eq:uniform-schur}
D(s)=tI-PBP+mPB^2P+O_m(\varepsilon^2),\qquad
\|BP\|^2=O_m(\varepsilon^2 L_\varepsilon).
\end{equation}
In particular,
\begin{equation}\label{eq:ordered-first}
\mu_\pm=t-\frac{\varepsilon}{m}(1\mp |z_\varepsilon|)
              +O_m(\varepsilon^2 L_\varepsilon).
\end{equation}
\end{lemma}

\begin{proof}
The spectral gap at $t$ and the norm bound for $C$ give the cluster
and $|\mu_\pm-t|=O_m(\sqrt\varepsilon)$. Eliminating the $Q$ component
of an eigenvector gives $D(s)p=sp$ for its nonzero $P$ component $p$.
On a fixed small interval about $t$ the derivative of $D(s)-sI$ is
$-I-PCQ R_s^2 QCP\le-I$. Both ordered eigenvalues therefore cross
zero exactly once, as $D(s)\to tI$ uniformly on that interval.
This identifies the roots in order.

Put $\kappa(s)=-\log(2|\sin(s/2)|)$ and write $d$ for circular
distance. The pointwise constraint $g\le1$ gives, for every $x$,

\begin{equation}\label{eq:log-tail}
\int\log_+\frac{\varepsilon}{d(x,y)}\,d\nu_\varepsilon(y)
=\int_0^\varepsilon\nu_\varepsilon(\{y:d(x,y)<r\})\,\frac{dr}{r}
\le\frac1\pi .
\end{equation}

Thus $\iint|\kappa(x-y)|\,d\nu_\varepsilon(x)d\nu_\varepsilon(y)
=O(1+L_\varepsilon)$. If $p\in PH$ is a unit vector, then
$Bp=\Nop(gp)$ and $Cp=\Nop(g(p+c_p))$, where
$c_p=\int gp\,ds/(2\pi(1-\varepsilon))=O_m(\varepsilon)$.
For either input $f$ to $\Nop$, the kernel formula gives
\begin{equation}\label{eq:log-energy}
\|\Nop f\|_H^2=\frac1\pi\iint f(x)f(y)\kappa(x-y)\,dx\,dy .
\end{equation}
It follows that $\|BP\|^2+\|CP\|^2=O_m(\varepsilon^2L_\varepsilon)$.
Replacing $p+c_p$ by $p$ costs $O_m(\varepsilon^3 L_\varepsilon)$
in this quadratic form. Since $\|PCP\|=O_m(\varepsilon)$ and
$P(C-B)P=O_m(\varepsilon^2)$ by their defining forms, we get
$\|QCp\|^2=\|Bp\|^2+O_m(\varepsilon^2)$.

Write $R_*=(tI-QTQ)^{-1}$. The resolvent identity gives
$\|R_s-R_*\|=O_m(\sqrt\varepsilon)$ in the stated range.
On $e_{n,a}$ with $n\ne m$, $R_*-mI$ has eigenvalue $m^2/(n-m)$, and
$|\E(Cp,e_{n,a})|\le C_m\varepsilon/\sqrt n$ by the formula for $Cp$.
Since $\sum_{n\ne m}1/(n|n-m|)<\infty$,
$\E(QCp,R_sQCp)=m\|Bp\|^2+O_m(\varepsilon^2)$.
This proves \eqref{eq:uniform-schur} by polarization. The eigenvalues
of $PBP$ are $(\varepsilon/m)(1\pm|z_\varepsilon|)$, by writing out
the products of $e_{m,1}$ and $e_{m,2}$. The root ordering now gives
\eqref{eq:ordered-first}.
\end{proof}

\subsection{The comparison at even indices}

\begin{lemma}\label{lem:balanced}
Fix $m\ge1$ and $N$ distinct points $\theta_1,\ldots,\theta_N$ on the
circle satisfying
\[
\sum_{j=1}^N e^{2im\theta_j}=0.
\]
Let $G_\varepsilon$ be the union of arcs of length
$\ell=2\pi\varepsilon/N$ centered at these points, and put
$E_\varepsilon=\Gamma\setminus G_\varepsilon$. For
$i=2m-1,2m$, as $\varepsilon\downarrow0$,
\[
\sigma_i(E_\varepsilon)
=m+m\varepsilon-\frac{2m^2}{N}\,
\varepsilon^2\log(1/\varepsilon)+O(\varepsilon^2).
\]
The implicit constant may depend on $m$ and the centers.
\end{lemma}

\begin{proof}
Here $g=\ind_{G_\varepsilon}$. For a unit $p\in PH$, the moment
condition gives $\sum_j p(\theta_j)^2=N/(2\pi m)$ and
$\int g p^2\,ds=\varepsilon/m$. Indeed $p^2$ has only the frequencies
$0,\pm2m$, and the arcs are of equal length. In \eqref{eq:log-energy}
with $f=gp$, distinct arcs contribute $O(\varepsilon^2)$ since their
centers are fixed and distinct. On the $j$th arc, $p=p(\theta_j)+O_m(\ell)$.
Rescaling an arc of length $\ell$ to unit length gives a kernel integral
$\ell^2\log(1/\ell)+O(\ell^2)$ on its square, by integrability of
$\log|x-y|$. Consequently, uniformly in $p$,
\[
\|Bp\|^2=\frac{\ell^2L_\varepsilon}{\pi}\sum_jp(\theta_j)^2+
 O(\varepsilon^2)=\frac{2}{Nm}\varepsilon^2L_\varepsilon+O(\varepsilon^2).
\]
By \eqref{eq:uniform-schur} the two reciprocals both equal
$(1-\varepsilon)/m+(2/N)\varepsilon^2L_\varepsilon+O(\varepsilon^2)$.
\end{proof}

\begin{proof}[Proof of Theorem~\ref{thm:comparison}]
The $2m+1$ complementary arc centers of $\mathcal I_{1-\varepsilon}^{2m+1}$
satisfy the moment condition by the geometric series formula.
The two centers of the gaps in $F_{m,\varepsilon}$ also satisfy it,
since $e^{2im\theta}$ takes the values $1$ and $-1$ there.
Subtract the two expansions in Lemma~\ref{lem:balanced}.
\end{proof}

The first-order matrix in \cite[Section~3.2]{KOTV} is scalar for
both configurations. Lemma~\ref{lem:balanced} gives a nonzero term of
order $\varepsilon^2\log(1/\varepsilon)$ in each case. In particular,
the $O(\varepsilon^2)$ remainder in Lemma~3.1 of the authors' version
\cite[arXiv version~2]{KOTV} does not hold for these shrinking arcs.

\subsection{The minima and their boundary mass}

\begin{theorem}\label{thm:global-even}
For every fixed $m\ge1$,
\[
 M_{2m}(\varepsilon)=m+m\varepsilon
 -m^2\varepsilon^2L_\varepsilon+o(\varepsilon^2L_\varepsilon).
\]
Suppose $\varepsilon_j\downarrow0$ and
$\lambda_{2m}(\rho_j)-M_{2m}(\varepsilon_j)
=o(\varepsilon_j^2 L_{\varepsilon_j})$.
Every weak limit of $(1-\rho_j)\,ds/(2\pi\varepsilon_j)$ is
$(\delta_x+\delta_y)/2$ with $e^{2im(y-x)}=-1$.
Conversely, every such pair occurs as a limit for a sequence satisfying this estimate.
\end{theorem}

\begin{proof}
Taking half the trace of $D(\mu_-)$ gives
\begin{equation}\label{eq:trace-global}
\mu_-\le(1-\varepsilon)/m+(m/2)\operatorname{tr}(PB^2P)+O_m(\varepsilon^2).
\end{equation}
By \eqref{eq:log-energy} and the addition formula for the two basis functions,

\begin{equation}\label{eq:trace-kernel}
\operatorname{tr}(PB^2P)=\frac{4\varepsilon^2}{m}
\iint\cos(m(x-y))\kappa(x-y)\,d\nu_\varepsilon(x)d\nu_\varepsilon(y).
\end{equation}

For $\nu_{\varepsilon_j}\rightharpoonup\nu$ it follows that
\begin{equation}\label{eq:atomic-bound}
\limsup_j\frac{\operatorname{tr}(PB^2P)}{\varepsilon_j^2L_{\varepsilon_j}}
\le\frac4m\sum_x\nu(\{x\})^2 .
\end{equation}
Indeed the integrand is bounded above by $\log_+(1/d(x,y))+O_m(1)$.
Truncating this logarithm at $L_\varepsilon$ costs $O(1)$ by
\eqref{eq:log-tail}. For $0<r<1$, the truncated function is bounded by
$L_\varepsilon$ on $\{d\le r\}$ and by $\log(1/r)$ elsewhere.
After division by $L_\varepsilon$, weak convergence of the product
measures bounds the limsup by $(\nu\otimes\nu)(\{d\le r\})$, since
this set is closed. Let $r\downarrow0$ to obtain the mass of the diagonal.

Take any sequence approximating the infimum to the accuracy in the
theorem and pass to a weakly convergent subsequence of the probability
measures. The two-gap competitor and \eqref{eq:ordered-first} imply
$|z_{\varepsilon_j}|=O_m(\varepsilon_j L_{\varepsilon_j})$.
Thus $\int e^{2im\theta}\,d\nu=0$. Every atom of $\nu$ has mass at most
$1/2$, since the rest of the measure must cancel its contribution.
In particular $\sum_x\nu(\{x\})^2\le1/2$. Taking reciprocals in
\eqref{eq:trace-global} and using \eqref{eq:atomic-bound} gives
\[
 \liminf_{j\to\infty}
 \frac{\lambda_{2m}(\rho_j)-m-m\varepsilon_j}
 {\varepsilon_j^2 L_{\varepsilon_j}}
 \ge -2m^2\sum_x\nu(\{x\})^2\ge-m^2 .
\]
The two-gap value in Lemma~\ref{lem:balanced} supplies the matching
upper bound along every sequence $\varepsilon_j\downarrow0$.
Consequently equality holds throughout for every weak limit of an
almost minimizing sequence. Equality in the sum of squares forces
two atoms of mass $1/2$. Their phases must be opposite by the vanishing
moment. Conversely, placing equal gaps at any such pair gives the
required sequence by Lemma~\ref{lem:balanced}.
\end{proof}

For $0<s<1$ let $G_s^m$ be the union of the $2m$ arcs of length
$\pi s/m$ centered at the zeros of $\sin m\theta$. Its complement
agrees, up to rotation, with $\mathcal I_{1-s}^{2m}$.

\begin{theorem}\label{thm:odd}
For each fixed $m\ge1$,
\[
M_{2m-1}(\varepsilon)
=m+\frac{m\pi^2}{6}\varepsilon^3+O_m(\varepsilon^{7/2}).
\]
If $\lambda_{2m-1}(\rho_\varepsilon)
=M_{2m-1}(\varepsilon)+o(\varepsilon^3)$ for admissible
$\rho_\varepsilon$, there are rotations $R_\varepsilon$ such that
\[
\big\|(1-\rho_\varepsilon)-
\mathbf1_{R_\varepsilon G_\varepsilon^m}\big\|_{L^1(\Gamma)}
=o(\varepsilon).
\]
\end{theorem}

\begin{proof}
In the exact reduction \eqref{eq:schur}, let $u$ be the unit
$P$ component of an eigenvector at $\mu_+$, normalized after projection.
Since $\|QCu\|^2\le\|C\|\E(Cu,u)$, we have
\[
 t-\mu_+\ge(1-O_m(\sqrt\varepsilon))\E(Cu,u)
 \ge(1-O_m(\sqrt\varepsilon))\int_\Gamma gu^2\,ds .
\]

Every such $u$ is a rotation of $p(\theta)=\sin(m\theta)/\sqrt{\pi m}$.
For $g$ of mass $2\pi s$ bounded between zero and one, the least
possible value of $\int_\Gamma gp^2\,ds$ is
\[
b(s):=\int_{G_s^m}p^2\,ds
=\frac1m\left(s-\frac{\sin(\pi s)}\pi\right),
\]
by filling the lowest level sets of $p^2$. Hence
$t-\mu_+\ge(1-O_m(\sqrt\varepsilon))b(\varepsilon)$ for every admissible density.

For the reverse estimate take $g=\mathbf1_{G_\varepsilon^m}$ and
restrict $T-C$ to the invariant subspace of odd functions satisfying
$v(\theta+\pi/m)=-v(\theta)$. Its orthogonal basis consists of the sine
modes of frequencies $(2j+1)m$, $j\ge0$. The top eigenvalue of this
restriction tends to $t$, so it belongs to the cluster and is at most
$\mu_+$. Testing with $p$, whose integral over $G_\varepsilon^m$
vanishes, gives $\mu_+\ge t-b(\varepsilon)$. The expansion of $b$ at zero
and reciprocation prove the eigenvalue estimate.

For a family as in the second assertion, rotate so that its projected
unit vector $u$ is $p$. The bounds just obtained give
$\int_\Gamma gp^2\,ds-b(\varepsilon)=o(\varepsilon^3)$.
Write $2\pi d=\int_{G_\varepsilon^m}(1-g)\,ds
=\int_{\Gamma\setminus G_\varepsilon^m}g\,ds$. For small $\varepsilon$,
$0\le d\le\varepsilon$ and $\varepsilon+d<1$. Among all displacements
of mass $2\pi d$ from $G_\varepsilon^m$ to its complement, the
smallest increase is obtained by removing the highest values of $p^2$
inside and adding the lowest values outside. Thus
\[
\int_\Gamma gp^2\,ds-b(\varepsilon)
\ge b(\varepsilon+d)+b(\varepsilon-d)-2b(\varepsilon)
=\frac{2\sin(\pi\varepsilon)}{\pi m}\bigl(1-\cos(\pi d)\bigr).
\]
The last quantity is bounded below by $c_m\varepsilon d^2$, so
$d=o(\varepsilon)$. Since $\|g-\mathbf1_{G_\varepsilon^m}\|_1=4\pi d$
in the rotated coordinates, the conclusion follows.
\end{proof}

At the first index Theorem~\ref{thm:main} identifies the partition
for every $\varepsilon$, allowing the next term to be calculated.

\begin{theorem}\label{thm:full-asymptotic}
As $\varepsilon\downarrow0$,

\[
M_1(\varepsilon)=1+\frac{\pi^2}{6}\varepsilon^3-\frac{\pi^2}{8}\varepsilon^4+o(\varepsilon^4).
\]

\end{theorem}

\begin{proof}
Center the two Steklov arcs at $0$ and $\pi$. Their complementary
arcs have half-length $h=\pi\varepsilon/2$ and centers $\pi/2$ and
$3\pi/2$. Write $g$ for the indicator of their union. By simplicity
and the signs in Proposition~\ref{prop:two-arcs}, the first eigenfunction
is even under reflection in the real axis and odd under rotation by $\pi$.
Its mean is zero and its normalized $P$ component is
$e=\cos\theta/\sqrt\pi$, up to sign. Here $Ce=Be$ and
$PBe=re$, with $r=\int ge^2\,ds=\varepsilon-\sin(\pi\varepsilon)/\pi$.
With $b=QBe$ the exact equation \eqref{eq:schur} reads
$\mu_+=1-r+\E(b,R_{\mu_+}b)$.

The function $ge$ has zero integral on each gap. In \eqref{eq:log-energy}
we can therefore subtract the value of $\kappa$ at the difference of
the two centers from the cross integrals. The remaining kernel is
$o(1)$ there, and $\int|ge|\,ds=O(h^2)$, so these integrals are $o(h^4)$.
On a single gap centered at $s_0$, write $s=s_0+hx$ with $|x|\le1$.
Then $e(s)=\pm\sin(hx)/\sqrt\pi$, and
$\kappa(h(x-y))=-\log h-\log|x-y|+O(h^2)$ uniformly off the diagonal.
The constant again integrates to zero. Since $\log|x-y|$ is integrable,
the contribution of each gap divided by $h^4$ tends to $J/\pi^2$, where

\[
 J=-\int_{-1}^{1}\!\int_{-1}^{1}xy\log|x-y|\,dx\,dy
 =-2\int_0^2\left(\frac23-s+\frac{s^3}{6}\right)\log s\,ds=1.
\]

Since $r=O(h^3)$, we obtain $\|b\|^2=2h^4/\pi^2+o(h^4)$.
Moreover $b/h^2\rightharpoonup0$ because for each fixed $n\ne1$,
$\E(b,e_{n,a})=\int ge e_{n,a}\,ds=O_n(h^3)$, by subtracting
$e_{n,a}(s_0)$ on each gap. The operator $R_*-I$ is compact and
$R_{\mu_+}\to R_*$ in norm. Hence
$\E(b,R_{\mu_+}b)=\|b\|^2+o(h^4)$. Substituting and taking the
reciprocal gives the expansion. In particular, the Rayleigh quotient
$(1-r)^{-1}$ of $e$ exceeds $M_1(\varepsilon)$ by
$(\pi^2/8)\varepsilon^4+o(\varepsilon^4)$.
\end{proof}

\subsection{Maximizing densities}

\begin{theorem}\label{thm:even-max}
For each fixed $m\ge1$,
\[
 S_{2m}(\varepsilon)=m+2m\varepsilon
       -m\varepsilon^2L_\varepsilon+o(\varepsilon^2L_\varepsilon).
\]
Suppose $S_{2m}(\varepsilon_j)-\lambda_{2m}(\rho_j)
=o(\varepsilon_j^2L_{\varepsilon_j})$ and $\varepsilon_j\downarrow0$.
Every weak limit of $(1-\rho_j)\,ds/(2\pi\varepsilon_j)$ is the
uniform probability measure on a rotation of the $2m$th roots of unity.
\end{theorem}

\begin{proof}
Write $\nu=\nu_\varepsilon$. For a unit vector
$p(\theta)=\cos(m\theta-\phi)/\sqrt{\pi m}$ in $PH$,
\eqref{eq:uniform-schur} gives

\begin{equation}\label{eq:max-form}
\E(D(\mu_-)p,p)=t-\frac{2\varepsilon}{m}
+\frac{2\varepsilon}{m}\int\sin^2(m\theta-\phi)\,d\nu
+m\|Bp\|^2+O_m(\varepsilon^2).
\end{equation}

The minimum of the left side over $p$ equals $\mu_-$.

For a trial density take $g$ constant on the $2m$ arcs of length
$\sqrt{\varepsilon}$ centered at $j\pi/m$, $0\le j<2m$, and zero
elsewhere. The required constant is $\pi\sqrt{\varepsilon}/m\le1$
for small $\varepsilon$. Set $\phi=0$ in \eqref{eq:max-form}.
The sine-squared integral is $O_m(\varepsilon)$. In the logarithmic
kernel formula for $\|Bp\|^2$, distinct arcs contribute $O_m(\varepsilon^2)$.
On each arc $p=(-1)^j/\sqrt{\pi m}+O_m(\varepsilon)$, the mass of
$g\,ds$ is $\pi\varepsilon/m$, and the mean of the kernel $\kappa$ on its square is $\tfrac12L_\varepsilon+O(1)$.
Consequently $m\|Bp\|^2=\varepsilon^2L_\varepsilon/m+O_m(\varepsilon^2)$.
This bounds the infimum of $\mu_-$ from above by
$t-2\varepsilon/m+\varepsilon^2L_\varepsilon/m+O_m(\varepsilon^2)$.

Along any sequence as in the theorem choose $p$ attaining equality
in \eqref{eq:max-form}. The trial bound and $\|Bp\|^2\ge0$ imply
$\int\sin^2(m\theta-\phi)\,d\nu=O_m(\varepsilon L_\varepsilon)$.
Rotate the circle to make $\phi=0$. The union of the $2m$ arcs of
radius $r_\varepsilon=\sqrt\varepsilon L_\varepsilon$ centered at
$j\pi/m$ then carries mass $1-O_m(1/L_\varepsilon)$ under $\nu$:
off this union the sine squared is at least $c_mr_\varepsilon^2$.
Denote the masses of these arcs by $a_j$.

In terms of $\nu$, the kernel formula reads
\[
 m\|Bp\|^2=4\pi m\varepsilon^2\iint
 p(s)p(s')\big[-\log(2|\sin((s-s')/2)|)\big]\,d\nu(s)\,d\nu(s').
\]
The integrand is bounded below uniformly. Indeed, if two nearby
points have $p$ of opposite signs, then
$|p(s)p(s')|\le C_md(s,s')^2$ by the bounded derivative of $p$,
where $d$ is circular distance. On the square of any one of the
$2m$ arcs above, $p(s)p(s')=(1+o(1))/(\pi m)$, and the kernel is at least
$\log(1/(2r_\varepsilon))=(\tfrac12-o(1))L_\varepsilon$.
Keeping just these squares in the integral therefore gives
\[
 m\|Bp\|^2\ge (2-o(1))\varepsilon^2L_\varepsilon
       \sum_{j=0}^{2m-1}a_j^2-O_m(\varepsilon^2).
\]
Since $\sum_j a_j=1-o(1)$, Cauchy--Schwarz gives
$\sum_j a_j^2\ge1/(2m)-o(1)$. Substitution in \eqref{eq:max-form}
matches the trial bound to order $o(\varepsilon^2L_\varepsilon)$.
Taking reciprocals yields the asserted expansion.
For a sequence attaining that accuracy, equality in the limit forces
$a_j\to1/(2m)$ for every $j$. The arc radii vanish. Undoing the rotations
and taking a convergent subsequence of their angles proves the claim
about weak limits.
\end{proof}

\begin{theorem}\label{thm:odd-max}
For each fixed $m\ge2$ there are $0<c_m\le C_m<\infty$ such that,
for all sufficiently small $\varepsilon>0$,
\[
 c_m\varepsilon^2\le S_{2m-1}(\varepsilon)
 -\frac{m}{1-\varepsilon}\le C_m\varepsilon^2.
\]
For $m=1$ we have $S_1(\varepsilon)=1/(1-\varepsilon)$.
For every $m\ge1$, if
$S_{2m-1}(\varepsilon_j)-\lambda_{2m-1}(\rho_j)=O(\varepsilon_j^2)$
and $\varepsilon_j\downarrow0$, every weak limit $\nu$ of
$(1-\rho_j)\,ds/(2\pi\varepsilon_j)$ has finite logarithmic energy and
satisfies $\int e^{2im\theta}\,d\nu=0$. In particular it has no atoms.
\end{theorem}

\begin{proof}
The larger root $\mu_+$ is bounded below by half the trace of $D(\mu_+)$.
Hence \eqref{eq:uniform-schur} gives
\[
\mu_+\ge(1-\varepsilon)/m+(m/2)\operatorname{tr}(PB^2P)-O_m(\varepsilon^2).
\]
The nonnegativity of $PB^2P$ gives the upper bound for $S_{2m-1}$.
For $m\ge2$ use $\rho=(1-\varepsilon)(1+\varepsilon\cos((2m-1)\theta))$
in \eqref{eq:odd-oscillation}. It is admissible, and the strictly
positive quadratic coefficient gives the lower bound. The value at $m=1$
is \cite[Theorem~1.7(1)]{KOTV}.

Along any sequence as in the theorem, comparison with the constant
density gives $\mu_+\le(1-\varepsilon)/m+O_m(\varepsilon^2)$.
Thus $\operatorname{tr}(PB^2P)=O_m(\varepsilon^2)$, and
\eqref{eq:ordered-first} gives $z_\varepsilon\to0$.
By \eqref{eq:trace-kernel}, since
$(1-\cos(m\theta))\kappa(\theta)$ is bounded, the logarithmic energies
$\iint\kappa(x-y)\,d\nu_\varepsilon(x)d\nu_\varepsilon(y)$ are
uniformly bounded. The kernel is lower semicontinuous and bounded below,
so the weak limit has finite logarithmic energy, and hence no atoms.
\end{proof}

\subsection{Multiplicity at the extrema}

\begin{theorem}\label{thm:multiplicities}
For each fixed $m\ge1$ and all sufficiently small $\varepsilon>0$, the
multiplicities at every global extremizer in the relaxed class of mass
$2\pi(1-\varepsilon)$ are as follows:
\[
\begin{array}{c|cc}
 & \text{minimum} & \text{maximum}\\ \hline
\lambda_{2m-1} & 1 & 2\\
\lambda_{2m} & 2 & 1 .
\end{array}
\]
\end{theorem}

\begin{proof}
For a single gap of length $2\pi\varepsilon$ one has $|z_\varepsilon|\to1$,
whereas the constant density gives $z_\varepsilon=0$.
Comparing the reciprocals in \eqref{eq:ordered-first} with these two
test densities gives $|z_\varepsilon|\to1$ at odd-index minima and
even-index maxima. There $\lambda_{2m}-\lambda_{2m-1}
=2m\varepsilon+o(\varepsilon)$, proving simplicity.
At the other two extrema, $|z_\varepsilon|\to0$ by the same comparison.

Suppose that one of the latter eigenvalues is simple along a sequence
$\varepsilon\downarrow0$. Choose real eigenfunction traces $v_\varepsilon$
normalized in $L^2(\Gamma)$. The equation
$|D_\theta|v_\varepsilon=\lambda\rho v_\varepsilon$ bounds them in
$H^1(\Gamma)$. After passage to a subsequence they converge uniformly
to $v$, and $\rho v_\varepsilon\to v$ in $L^2$, since
$\int g\,ds\to0$ and $0\le g\le1$. Hence
$|D_\theta|v=mv$ and $v=\pi^{-1/2}\cos(m\theta-\phi)$ for some $\phi$.

By the first-variation formula for a simple eigenvalue
\cite[Lemma~2.2(d)]{KOTV}, the missing density $g$ minimizes
$\int g v_\varepsilon^2\,ds$ at a minimizing density and maximizes
it at a maximizing density, with the same box and mass constraints.
Comparing with a single gap centered at a minimum or maximum of
$v^2$ and using uniform convergence gives
$\int v^2\,d\nu_\varepsilon\to\min v^2$ or $\max v^2$, respectively.
Since $2\pi v^2=1+\Re(e^{-2i\phi}e^{2im\theta})$, this forces
$|z_\varepsilon|\to1$, a contradiction. The cluster has exactly two
eigenvalues, which proves the claimed multiplicities.
\end{proof}

The limiting distributions leave several finite-length questions open.
For $k=2$ the two concentration points are a quarter-circle apart, but
the comparison does not identify an exact minimizing partition at a
fixed positive gap length. For odd $k\ge3$ the corresponding question
is whether the asymptotically optimal system of equal gaps remains
optimal for every $0<\alpha<1$. On the maximizing side, the number and
spacing of the saturated arcs and uniqueness up to rotation remain
undetermined for general $k\ge2$.

\medskip
\noindent\textbf{Funding.} This research did not receive any specific
grant from funding agencies in the public, commercial, or not-for-profit sectors.

\smallskip
\noindent\textbf{Conflict of interest.} The author declares no conflict of interest.

\smallskip
\noindent\textbf{Data availability.} No datasets were generated or
analyzed during this study.

\end{document}